\documentclass[11pt,reqno]{amsart}
\usepackage[T1]{fontenc}
\usepackage[utf8]{inputenc}
\usepackage{lmodern,amsmath,amssymb,mathtools,microtype}
\usepackage[colorlinks, linkcolor=blue,citecolor=blue]{hyperref}
\DeclareMicrotypeSet*[expansion]{bodytext}{encoding=T1, family={rm*,sf*}}
\hypersetup{
  pdftitle={Distributional properties of nα + θ log n},
  pdfauthor={Bo Tan, Zhen Zhang, Qing-Long Zhou}
}
\numberwithin{equation}{section}
\newtheorem{theorem}{Theorem}[section]
\newtheorem{lemma}[theorem]{Lemma}
\newtheorem{remark}[theorem]{Remark}
\newtheorem{proposition}[theorem]{Proposition}
\newcommand{\N}{\mathbb{N}}
\newcommand{\Z}{\mathbb{Z}}
\newcommand{\R}{\mathbb{R}}
\newcommand{\T}{\mathbb{T}}
\newcommand{\e}{\mathrm{e}}
\newcommand{\dd}{\,\mathrm{d}}
\newcommand{\norm}[1]{\lVert#1\rVert}
\allowdisplaybreaks[2]
\title{Distributional properties of $n\alpha+\theta\log n$}
\author[B. Tan, Z. Zhang, Q.L. Zhou]{Bo Tan, \ \  Zhen Zhang, \ \ Qing-Long Zhou}
\date{}

\begin{document}

\begin{abstract}
We consider the distributional properties of the sequence
\(n\alpha+\theta\log n\).  
It is well known that this sequence is uniformly distributed modulo one if and only if \(
\alpha\in\mathbb{R}\setminus \mathbb{Q}\).
We characterize its Poissonian pair correlation (PPC) property: it holds
if and only if \(\theta\neq 0\) and \(\alpha\in\mathbb{R}\setminus\mathbb{Q}\)
satisfies \(\log q_{j+1}=o(q_j)\) along the continued fraction convergents
\(p_j/q_j\) with \(\theta(p_j/q_j-\alpha)>0\). 
We also prove the Borel--Cantelli property for every  \(\alpha\in\mathbb{R}\) and \(\theta\not=0\).
\end{abstract}
\maketitle

\section{Introduction}
In this paper we study the distributional properties of the sequence
\[
n\alpha+\theta\log n \pmod 1,
\]
where \(\alpha,\theta\in\mathbb{R}\). We are interested in three
properties: uniform distribution modulo one, the Borel--Cantelli
property, and the Poissonian pair correlation property. When
\(\theta=0\), the sequence reduces to the classical Kronecker sequence
\(n\alpha\), whose distributional behavior is well understood and serves
as a natural benchmark for the perturbed sequence above.

A sequence \((x_n)\) on the circle \(\mathbb{T}=\mathbb{R}/\mathbb{Z}\)
is said to be \emph{uniformly distributed modulo one} if, for every
interval \(J\subset\mathbb{T}\),
\[
\lim_{N\to\infty}\frac1N\sharp\{1\le n\le N:x_n\in J\}=\lambda(J),
\]
where \(\lambda\) is normalized Lebesgue measure. 

By Weyl's criterion
\cite{Weyl}, the Kronecker sequence \((n\alpha)\) is uniformly
distributed modulo one exactly when \(\alpha\) is irrational, while the
sequence \((\theta\log n)\) is never uniformly distributed. Rauzy
\cite{Rauzy} proved that, for any real sequence \((y_n)\) and any
\(\theta\in\mathbb{R}\), the sequence \((y_n+\theta\log n)\) is
uniformly distributed modulo one if and only if \((y_n)\) is (see also
\cite[\S2.12.31, Note~(0)]{SP}). Consequently, the sequence
\( (n\alpha+\theta\log n)\)
is uniformly distributed precisely when \(\alpha\) is irrational. For convenience of the reader, we give a direct proof of this property
in Proposition~\ref{prop:ud}.

Uniform distribution concerns the frequency with which a sequence visits
a fixed interval. If the target interval is not fixed but shrinks, as in
the case of a target \(y\in\mathbb{T}\) and radii \(r_n\to0\), one may
ask whether \(x_n\) visits \(B(y,r_n)\) infinitely often. Here
\(B(y,r)=\{x\in\mathbb{T}:\|x-y\|<r\}\), where
\(\|t\|=\min_{k\in\mathbb{Z}}|t-k|\). Following this line of thought, we say that a
sequence \((x_n)\) is a \emph{Borel--Cantelli sequence} if for every
nonincreasing sequence of positive radii \((r_n)\) satisfying
\(r_n\to0\) and \(\sum_{n\ge1}r_n=\infty\),
\[
\lambda\!\left(\limsup_{n\to\infty}B(x_n,r_n)\right)=1.
\]
Thus each such sequence of radii gives infinitely many visits for almost
every target \(y\). 
The condition \(\sum_n r_n=\infty\) is necessary;
otherwise the first Borel--Cantelli lemma gives
\(\lambda(\limsup_n B(x_n,r_n))=0\).

Kurzweil \cite{Kurzweil} showed that the Kronecker sequence \((n\alpha)\)
has the Borel--Cantelli property exactly when \(\alpha\) is irrational
with bounded partial quotients. Boshernitzan and Chaika
\cite[Example~2]{BC} proved the
Borel--Cantelli property  of \((\theta\log n)\) for every
\(\theta\ne0\). Therefore, these two classes of special sequences serve as examples
showing that uniform distribution and the Borel--Cantelli property are
independent: neither one implies the other.

Pair correlation goes further and counts distances between the terms of
the sequence \((x_n)\) itself. For the
first \(N\) points on the circle the mean gap is \(1/N\). At this scale,
for \(s>0\), put
\[
R_N(s)=\frac1N\sharp\{1\le m,n\le N:m\ne n,\ \|x_m-x_n\|\le s/N\}.
\]
We say that a sequence has \emph{Poissonian pair correlation} (PPC) if
\[
R_N(s)\to 2s
\]
for every \(s>0\). Here \(2s\) is the almost-sure limit for independent
uniform random points on \(\mathbb{T}\). Indeed, for \(N>2s\), each
ordered pair of distinct indices is counted with probability \(2s/N\),
and thus \(\mathbb{E}R_N(s)=2s(1-1/N)\).

Aistleitner, Lachmann and Pausinger \cite{ALP} and Grepstad and Larcher
\cite{GL} proved independently that PPC implies uniform distribution.
Moreover, the criterion of Boshernitzan and Chaika \cite[Remark~6]{BC}
shows that PPC implies the Borel--Cantelli property as well. Hence PPC
implies both uniform distribution and the Borel--Cantelli property.
However, neither implication is reversible: no Kronecker sequence
\((n\alpha)\) has PPC  (see~\cite{LS} for more information).

Rudnick and Sarnak \cite[Theorem~1]{RS} proved that, for each integer
$d\ge2$, the sequence $(\alpha n^d)$ has PPC for Lebesgue almost every
$\alpha$. For sequences of the form $\alpha(n+\log n)$ and
$\alpha n\log n$, Aistleitner, El-Baz and Munsch
\cite[Open Problems~2 and~3]{AEM} asked whether PPC holds for almost
every $\alpha$. We answered the question affirmatively for these two classes of
sequences in \cite{TZZ1} and \cite{TZZ2}, respectively. The first sequence \(\alpha(n+\log n)\) corresponds to \(\theta=\alpha\)
in our family. For \(n\alpha+\theta\log n\) with fixed \(\theta\ne0\),
Yesha \cite[Theorem~1.1]{Yesha} proved PPC for every non-Liouville
irrational \(\alpha\).

In this paper we continue the above study with the aim of characterizing
the three distributional properties of the sequence
\(x_n=n\alpha+\theta\log n\), and we shall use this notation throughout.
By the above, when studying the PPC and Borel--Cantelli properties of this sequence we
may assume \(\theta\ne0\).

For irrational $\alpha$, let $p_j/q_j$ be its continued fraction
convergents, indexed from $p_0/q_0=\lfloor\alpha\rfloor/1$.

\begin{theorem}\label{thm:ppc}
Let $x_n=n\alpha+\theta\log n$ with $\theta\ne0$. The sequence $(x_n)$ has Poissonian pair correlation
if and only if $\alpha$ is irrational and
\begin{equation}\label{eq:criterion}
 \lim_{\substack{j\to\infty\\ \theta(p_j/q_j-\alpha)>0}}
       \frac{\log q_{j+1}}{q_j}=0 .
\end{equation}
\end{theorem}

For $\theta>0$ the limit is taken over convergents from above, and
for $\theta<0$ over convergents from below.
Every non-Liouville irrational satisfies \eqref{eq:criterion} for both
signs, since in this case $\log q_{j+1}=O_\alpha(\log q_j)$ as $j\to\infty$.

\begin{remark}[The role of the sign] 
The PPC property can depend on the sign. For example, define
\(\alpha=[0;a_1,a_2,\ldots]\) recursively by
\[
 a_{j+1}=
 \begin{cases}
  1, & j\ \text{odd},\\
  \lceil\exp(q_j)\rceil, & j\ \text{even},
 \end{cases}
 \qquad q_{-1}=0,\quad q_0=1.
\]
Since \(q_{j+1}=a_{j+1}q_j+q_{j-1}\), we have
\[
 \frac{\log q_{j+1}}{q_j}
 =\frac{\log a_{j+1}}{q_j}
   +O\!\left(\frac{\log(2q_j)}{q_j}\right)
 \xrightarrow{j\to\infty}
 \begin{cases}
  0, & j\ \text{odd},\\
  1, & j\ \text{even}.
 \end{cases}
\]
Thus \((n\alpha+\log n)\) has PPC and \((n\alpha-\log n)\) does not.
Both sequences are uniformly distributed and, by
Theorem~\ref{thm:bc}, both have the Borel--Cantelli property.
\end{remark}

\begin{remark}[R\"ussmann   and Brjuno conditions]\label{re}
Fix an irrational \(\alpha\) and \(\theta\not=0\).
The following conditions are equivalent.
\begin{enumerate}
\item[\textup{(I)}] The number \(\alpha\) satisfies the R\"ussmann condition
 \[\log q_{j+1}=o(q_j)\quad  \text{ as} \quad j\to\infty.\]
\item[\textup{(II)}] Both \((n\alpha+\theta\log n)\) and
 \((n\alpha-\theta\log n)\) have PPC.
\item[\textup{(III)}] For every real-analytic \(f\colon \T\to\R\) with
 \(\int_\T f\dd\lambda=0\), there is a real-analytic
 \(u\colon \T\to\R\) satisfying the cohomological equation
 \[
  u(x+\alpha)-u(x)=f(x),\qquad x\in\T.
 \]
\end{enumerate}
Theorem~\ref{thm:ppc} applied to both signs gives
\(\textup{(I)}\Longleftrightarrow\textup{(II)}\), since the two
subsequences together exhaust all convergents. The equivalence of \textup{(I)} and \textup{(III)} is due to Bounemoura
\cite[p.~343]{Bo}. This yields the equivalence of the three conditions.
However, a direct proof of the equivalence of \textup{(II)} and
\textup{(III)} is of independent interest. We give such a proof in
Appendix~\ref{app:co} without relying on \textup{(I)}.

For comparison, we recall that \(\alpha\) satisfies the Brjuno
condition if \(\sum_{j\ge0}\log q_{j+1}/q_j<\infty\); this condition is
stronger than the R\"ussmann condition \(\log q_{j+1}=o(q_j)\). In the context of small
divisors, the Brjuno condition characterizes the optimal arithmetic
condition for analytic linearization of circle diffeomorphisms.
\end{remark}

We outline the proof of Theorem~\ref{thm:ppc} for \(\alpha\in\mathbb{R}\setminus\mathbb{Q}\)
and $\theta>0$.
Our proof of sufficiency in Theorem~\ref{thm:ppc} follows the
strategy of Yesha \cite[\S1.2 and \S\S3--6]{Yesha} throughout.
For the reader's convenience, we give a self-contained account of
the argument, including proofs of Yesha's results in the form
needed here.

By symmetry, $NR_N(s)/2$ counts the corresponding pairs
with $m>n$.  For $N>2s$ each such pair determines
a unique integer $k$ such that $|x_m-x_n-k|\le s/N$. With \(m=n+h\)  \((h\ge1)\), the condition becomes
\begin{equation}\label{app-cond}
 \left|h\alpha+\theta\log(1+h/n)-k\right|\le s/N.   
\end{equation}
Fix \(\delta,\eta>0\) with \(\delta+\eta<1\). If \(N\) is large enough,
\(n\ge\delta N\) and \(h\ge\eta N\), then for given \(h,k\) the
possible \(n\) lie in an interval about the positive root of
\(h\alpha+\theta\log(1+h/x)=k\). The length of this interval can be
controlled via the derivative, so the number of integers in it depends
on the fractional part of the root. For a fixed \(N\) we take one root for each \((h,k)\) with
\((h/N,k-h\alpha)\) in a fixed compact axis-parallel rectangle of positive area in \((0,\infty)^2\).
As \(N\to\infty\), the proportion of their fractional parts lying in any
fixed interval \(J\subset[0,1)\) tends to the length \(|J|\).
For non-Liouville irrationals, this follows from Yesha's
equidistribution theorem \cite[Proposition~3.1]{Yesha}. To treat
every irrational \(\alpha\), we use Weyl--van der Corput differencing
in the two directions given by consecutive convergents of \(\alpha\).
We thus extend the asymptotic formula of \cite[Lemma~4.3]{Yesha}
to all irrational \(\alpha\). The pairs \((n,h)\) with \(n\ge\delta N\)
and \(h\ge\eta N\) contribute \(s(1-\delta-\eta)^2N+o(N)\) to
\(NR_N(s)/2\).

In proving sufficiency, we need \eqref{eq:criterion} only to
control one rational slope in the count for small $h$.
To treat this range under the one-sided hypothesis, we modify the
argument of \cite[Lemma~5.1]{Yesha} by grouping the pairs according
to the rational slope $k/h$.
For $n\ge\delta N$ and
$h<\eta N$, all the fractions $k/h$ lie, for large $N$, in an
interval of length $O_{\theta,s,\delta}(1/N)$ above $\alpha$.
For a reduced fraction $p/q$ of least denominator in this interval
we have $p/q-\alpha\asymp_{\theta,s,\delta}1/N$, so the equivalent
condition \eqref{eq:rational} gives $\log N=o(q)$.
By Lemma~\ref{lem:slopes},
this fraction contributes $o(N)$ pairs and all others together
contribute $O_{\theta,s,\delta}(\eta N)$ pairs.
For $n<\delta N$ we allow every $m$ with $n<m\le N$. Following
Yesha \cite[Lemma~5.2]{Yesha}, we split the ranges of $n$ and $m$
into dyadic intervals and use Cauchy--Schwarz
to bound the number of such pairs by $O_{\alpha,\theta,s}(N\sqrt\delta)$.
Together with the main term, these bounds yield $R_N(s)\to2s$.

Conversely, if \eqref{eq:criterion} fails, we choose convergents
$p/q>\alpha$ and take $n$ near the point where the derivative of
$\alpha x+\theta\log x$ equals $p/q$. Taking $h$ divisible by $q$
gives $\gg N$ pairs with $h=o(N)$ at distance at most $1/N$
along a subsequence of $N$. For fixed $\eta>0$ these pairs eventually have
$h<\eta N$. Adding their contribution to the main term and letting
$\delta,\eta\to0$ gives $\limsup_{N\to\infty}R_N(1)>2$
(see Section~\ref{sec:ppc}).

\bigskip

For the sequence $(x_n=n\alpha+\theta\log n)$, the Borel--Cantelli property holds without any restriction on $\alpha$.

\begin{theorem}\label{thm:bc}
For every $\alpha\in\R$ and every $\theta\ne0$, the sequence $(x_n)$
is a Borel--Cantelli sequence.
\end{theorem}

In Proposition~\ref{prop:bc-diff}, we establish a criterion for the
Borel--Cantelli property of real sequences via the following
second-difference condition: the second differences eventually have
constant sign and absolute value comparable to \(n^{-2}\). For
\(x_n=n\alpha+\theta\log n\), the second differences are asymptotic
to \(-\theta/n^2\); the above criterion is then applied to prove
Theorem~\ref{thm:bc}.

\section{Uniform distribution and rational approximation}\label{sec:prelim}

From now on, we fix $x_n=n\alpha+\theta\log n$. Write $\{t\}=t-\lfloor t\rfloor$ and $\e(t)=\exp(2\pi\mathrm{i} t)$.
The following consequence of Rauzy's theorem \cite{Rauzy} was also
noted for irrational $\alpha$ by Yesha \cite[\S1.1, p.~3]{Yesha}.

\begin{proposition}\label{prop:ud}
The sequence $(x_n)$ is uniformly distributed modulo one if and only
if $\alpha$ is irrational.
\end{proposition}

\begin{proof}
Suppose $\alpha$ is irrational. For each nonzero integer $k$,
the partial sums of $\e(k\alpha n)$ are bounded by the geometric
sum formula. Since $\e(kx_n)=\e(k\alpha n)n^{2\pi\mathrm{i} k\theta}$,
partial summation gives
\[
 \left|\sum_{n\le N}\e(kx_n)\right|
 \ll_{\alpha,k} 1+\int_1^N\frac{2\pi |k\theta|}{t}\dd t
 \ll_{\alpha,k,\theta} 1+\log N .
\]
Dividing by $N$ and applying Weyl's criterion
\cite[Chapter~1, Theorem~2.1]{KN} gives uniform distribution.

If $\alpha=p/q$ with $p\in\Z$ and $q\in\N$, take $k=q$ and put
$t=2\pi q\theta$. Then $\e(qx_n)=n^ {\mathrm{i}t}$. 
Since \(u^ {\mathrm{i}t}\) is bounded and continuous on \((0,1]\), it is Riemann
integrable on \([0,1]\) (after assigning the value zero at \(u=0\)). Hence
\[
 \frac1N\sum_{n\le N}\e(qx_n)
 =N^ {\mathrm{i}t}\frac1N\sum_{n\le N}(n/N)^ {\mathrm{i}t}
 =N^ {\mathrm{i}t}\left(\int_0^1 u^ {\mathrm{i}t}\dd u+o(1)\right).
\]
The integral is $1/(1+\mathrm{i}t)$, so the modulus of the average tends to
$(1+t^2)^{-1/2}>0$. Weyl's criterion excludes uniform distribution.
\end{proof}

Since PPC implies uniform distribution \cite{ALP,GL}, it remains
to prove Theorem~\ref{thm:ppc} for irrational $\alpha$. 
For $n\ge\delta N$ with $\delta>0$ fixed, \eqref{app-cond} gives
$|k/h-\alpha|\le (|\theta|/\delta+s)/N$. Thus the fractions
$k/h$ in this range approach $\alpha$, though they need not be
convergents of $\alpha$. We therefore reformulate \eqref{eq:criterion}
in terms of all reduced fractions that approach \(\alpha\) from the
indicated side.

The continued fraction bounds
\begin{equation}\label{eq:cf}
 \frac1{q_j(q_{j+1}+q_j)}
 <\left|\alpha-\frac{p_j}{q_j}\right|
 <\frac1{q_jq_{j+1}}
\end{equation}
give
\[
 \frac1{q_j}\log\frac1{|p_j/q_j-\alpha|}
 =\frac{\log q_{j+1}}{q_j}
  +\frac{\log q_j+O(1)}{q_j}.
\]
The last term tends to zero. If a reduced fraction $p/q$ with
$q>0$ is not a convergent, Legendre's theorem gives
$|p/q-\alpha|\ge1/(2q^2)$. As $p/q$ approaches the irrational
number $\alpha$, we have $q\to\infty$. Thus for such fractions
sufficiently close to $\alpha$,
\[
 0\le\frac1q\log\frac1{|p/q-\alpha|}
 \le\frac{\log(2q^2)}q\to 0 .
\]
It follows that \eqref{eq:criterion} is equivalent to
\begin{equation}\label{eq:rational}
 \frac1q\log\frac1{|p/q-\alpha|}\to 0
 \quad\text{as }\frac pq\to\alpha,\quad
 (p,q)=1,\quad q>0,\quad \theta(\frac pq-\alpha)>0 .
\end{equation}

As in Yesha \cite[p.~1, following Theorem~1.1]{Yesha}, we reduce to
positive $\theta$ by reflection. Replacing $(\alpha,\theta)$ by
$(-\alpha,-\theta)$ reflects $(x_n)$ in $\T$, preserving distances
and Lebesgue measure. This leaves
both PPC and the Borel--Cantelli property unchanged. For irrational
$\alpha$, replacing $p/q$ by $-p/q$ at the same time also preserves
\eqref{eq:rational}. We may therefore assume $\theta>0$ in both proofs.

\section{Counting pairs with a prescribed rational slope}

Suppose $N>2s$ and write $m=n+h$ with $h\ge1$. A pair with
$\norm{x_{n+h}-x_n}\le s/N$ determines a unique integer $k$ by
\begin{equation}\label{eq:nearest}
 \left|h\alpha+\theta\log(1+h/n)-k\right|\le s/N.
\end{equation}
We group the pairs by the rational slope $k/h$. Since an interval \(I\) can be arbitrarily short and still contain a given slope,
all pairs with that slope contribute to the count; therefore the length
of \(I\) cannot be used to bound the count.
The next lemma shows that, after excluding one slope from the interval $I$, the corresponding count admits a bound proportional to $|I|$.

\begin{lemma}\label{lem:slopes}
Let $\alpha\in\R$, $\theta>0$, $s>0$, $N\in\N$ with $N>2s$,
and $1\le H\le N$. In all the counts below, $(n,h)\in\N^2$
satisfies
\[
 n+h\le N,\qquad h\le H,\qquad \norm{x_{n+h}-x_n}\le s/N,
\]
and $k$ is the integer in \eqref{eq:nearest}. Then
\begin{equation}\label{eq:location}
 \frac{N\theta}{n+h}-\frac{s}{h}
 \le N\left(\frac{k}{h}-\alpha\right)
 \le \frac{N\theta}{n}+\frac{s}{h}.
\end{equation}
For each reduced fraction $p/q$ with $1\le q\le H$,
\begin{equation}\label{eq:single}
 \sharp\{(n,h): k/h=p/q\}
 \ll_{s,\theta}\frac Nq\log\frac{2H}{q}.
\end{equation}
Let $I\subset\R$ be a bounded interval of positive length. Choose
any reduced fraction $a/b\in I$ of least positive denominator.
Then
\begin{equation}\label{eq:others}
 \sharp\{(n,h): k/h\in I,\ k/h\ne a/b\}
 \ll_{s,\theta} NH|I|.
\end{equation}
\end{lemma}

\begin{proof}
\eqref{eq:location} is a direct consequence of \eqref{eq:nearest} and
the basic fact that
\[
\frac{h}{n+h}\le \log(1+h/n)\le\frac hn.
\]

For fixed $h,k$ we use Yesha's derivative argument
\cite[proof of Lemma~5.1, following (5.3)]{Yesha}
(see also the proof of \cite[Lemma~2.1]{TZZ1}).
On $1\le x\le N-h$,
\[
 \left|\frac{\dd}{\dd x}\,\theta\log(1+h/x)\right|
 =\frac{\theta h}{x(x+h)}\ge\frac{\theta h}{N^2}.
\]
At any two solutions $n_1<n_2$ of \eqref{eq:nearest}, the function
values differ by at most $2s/N$. The mean value theorem gives
$n_2-n_1\le 2sN/(\theta h)$. Thus there are at most
$1+2sN/(\theta h)\ll_{s,\theta}N/h$ possible integers $n$.

Write $k/h=p/q$ in lowest terms, with $q>0$. Then
$(h,k)=(tq,tp)$ for a unique positive integer $t$, and $tq\le H$.
For fixed $p/q$, summing the preceding bound over $t$ gives
\[
 \sharp\{(n,h): k/h=p/q\}
 \ll_{s,\theta}\frac{N}{q}\sum_{1\le t\le H/q}\frac1t
 \ll_{s,\theta}\frac{N}{q}\log\frac{2H}{q},
\]
as claimed in \eqref{eq:single}.

For \eqref{eq:others} we reverse the order of summation. For each
$t$ we need to sum $1/q$ over the reduced fractions $p/q\in I$ with $q\le H/t$,
excluding the fraction $a/b$. 

For $Y\ge1$, list the reduced fractions $p/q\in I$ with
$1\le q\le Y$ in increasing order. Since $b$ is minimal, $a/b$
appears whenever the list is nonempty.  For each \(p/q\ne a/b\) in the list, let \(p'/q'\) denote its neighbor
in the direction of \(a/b\) (possibly \(p'/q'=a/b\)). 
Then the gap between \(p/q\) and \(p'/q'\) has length
\[
 \left|\frac pq-\frac{p'}{q'}\right|
 =\frac{|pq'-p'q|}{qq'}\ge\frac1{qY}.
\]
As \(p/q\) runs over the fractions in the list other than
\(a/b\), the above gaps all lie in \(I\) and are pairwise disjoint;
hence    their lengths 
sum to at most $|I|$,
\[
 \sum_{\substack{p/q\in I,\ (p,q)=1,\ 1\le q\le Y\\ p/q\ne a/b}}
 \frac1{qY}\le |I|.
\]
This also holds for the empty list. The choice of $a/b$ is independent
of $Y$, even if several fractions have denominator $b$.

Summing the bound $O_{s,\theta}(N/(tq))$ over $tq\le H$ and using
the above inequality with $Y=H/t$, we obtain
\begin{align*}
 \sharp\{(n,h): k/h\in I,\ k/h\ne a/b\}
 &\ll_{s,\theta}\sum_{1\le t\le H}\frac Nt
    \sum_{\substack{p/q\in I,\ (p,q)=1,\ 1\le q\le H/t\\p/q\ne a/b}}
       \frac1q \\
 &\le NH|I|\sum_{1\le t\le H}\frac1{t^2}
 \ll NH|I|. \qedhere
\end{align*}
\end{proof}

\section{The pair count away from the coordinate axes}

Throughout this section $\alpha$ is irrational and $\theta>0$.
In Proposition~\ref{prop:bulk} we shall count the pairs $1\le n<m=n+h\le N$
with $\norm{x_m-x_n}\le s/N$ for which $n/N$ and $h/N$ are bounded
away from zero. For $N>2s$ each such pair determines a unique integer
$k$ in \eqref{eq:nearest}. 

We first locate the possible integers $n$ for fixed $h,k$.
Following Yesha \cite[\S1.2 and (3.1)]{Yesha}, we put
\[
 u=\frac hN,\qquad v=k-\alpha h,\qquad
 F(v)=\frac1{\e^{v/\theta}-1}\quad(v>0).
\]
For $h,v>0$ the equation $\theta\log(1+h/x)=v$ has the unique
positive root $x=hF(v)$. For $v>s/N$, the monotonicity of $F$
shows that \eqref{eq:nearest} is equivalent to
\[
 hF(v+s/N)\le n\le hF(v-s/N).
\]
On each compact rectangle $R\subset(0,\infty)^2$ in the $(u,v)$-plane,
we have $v>s/N$ for all sufficiently large $N$. Expanding the two
endpoints gives
\begin{equation}\label{eq:root-window}
 hF(v\pm s/N)=hF(v)\mp su|F'(v)|+O(N^{-1})
\end{equation}
uniformly on $R$, since $h=Nu$ and $F''$ is bounded on a neighborhood
of the range of $v$. For smooth weights, Yesha uses the corresponding
linearization in \cite[proof of Lemma~4.2, (4.5)--(4.9)]{Yesha}.
The interval has bounded length, so to count its integer points we
need to know the position of \(hF(v)\) modulo one.

For each $N$ we count one root for each pair $(h,k)$ with $(u,v)\in R$.
If $|R|>0$, the next lemma says that the proportion of these roots
whose fractional parts lie in $J$ tends to $|J|$. For non-Liouville
irrational $\alpha$, this follows from Yesha's formula
\cite[(3.2)]{Yesha} by interchanging the first two coordinates and
approximating the indicator of $R\times J$ from above and below by
smooth functions. We give a proof for every irrational $\alpha$.

\begin{lemma}[{cf.~\cite[Proposition~3.1]{Yesha}}]\label{lem:roots}
For every compact rectangle $R\subset(0,\infty)^2$ and every
interval $J\subset[0,1)$,
\[
 \lim_{N\to\infty}\frac1N
 \sharp\{(h,k)\in\Z^2:(u,v)\in R,\ \{hF(v)\}\in J\}=|R|\,|J|,
\]
where $|R|$ denotes area and $|J|$ length.
\end{lemma}

\begin{proof}
We first count the points of the lattice
\[
\Lambda_N=\{(h/N,\;k-\alpha h)^{\mathsf T}:h,k\in\mathbb Z\}
\]
that lie in \(R\). For large \(N\), choose \(j\) such that
\(
q_jq_{j+1}\le N<q_{j+1}q_{j+2},
\)
and set
\[
P=(q_j/N,\;p_j-\alpha q_j)^{\mathsf T},\qquad
Q=(q_{j+1}/N,\;p_{j+1}-\alpha q_{j+1})^{\mathsf T}.
\]
Since \(q_jp_{j+1}-q_{j+1}p_j=\pm1\), the vectors \(P\) and \(Q\) form a
basis of \(\Lambda_N\), and \(|\det(P,Q)|=1/N\). By \eqref{eq:cf}
and the choice of \(j\),
\begin{equation}\label{eq:basis-lengths}
|P|\le\frac{\sqrt2}{q_{j+1}},\qquad
|Q|\le\frac{\sqrt2\,q_{j+1}}N\le\frac{\sqrt2}{q_j}.
\end{equation}
The fundamental parallelograms have area \(1/N\) and diameter at
most \(|P|+|Q|\to0\). Those parallelograms that meet \(\partial R\) have total area
\(o(1)\). Thus, for any fixed Riemann-integrable function \(g\) on \(R\),
\begin{equation}\label{eq:bulk-riemann}
S_N(g):=\frac1N\sum_{y\in\Lambda_N\cap R}g(y)
\to \int_R g(y)\dd y.
\end{equation}
Likewise, translating the lattice by any fixed integer multiple of \(P\) or \(Q\) 
moves only \(o(N)\) lattice points across \(\partial R\). Shifting the
argument of a function that is uniformly bounded on a neighborhood of \(R\)
by such a vector changes its sum \(S_N\) by \(o(1)\), even if the
function depends on \(N\).

Taking \(g=1\) gives \(\sharp(\Lambda_N\cap R)/N\to |R|\). This proves
the lemma if \(|R|=0\). For \(|R|>0\), we shall apply a triangular-array
version of Weyl's criterion \cite[Chapter~1, Theorem~2.1]{KN} to prove the result.
Write \(y=(u,v)^{\mathsf T}\) and \(\Phi(y)=uF(v)\), so that \(N\Phi(y)=hF(v)\).
For \(\ell\in\mathbb{Z}\), the mean of \(\e(\ell hF(v))\) over the lattice points in \(\Lambda_N\cap R\)  is
\[
 \frac{S_N(\e(\ell N\Phi))}{S_N(1)}.
\]
If we can show that, for every nonzero integer \(\ell\), the above means
tend to \(0\), then we have shown that all nonzero Fourier coefficients
of the sequence of empirical measures tend to \(0\). Here the \(N\)-th
empirical measure places a unit mass at \(\{NuF(v)\}\) for each lattice point
\((u,v)\in\Lambda_N\cap R\), and is then normalized. Consequently, this
sequence of empirical measures converges weakly to Lebesgue measure on
the unit interval, a property equivalent to the conclusion of the lemma.

Fix \(\ell\in\Z\setminus\{0\}\). Yesha \cite[Lemma~3.2, (3.3)]{Yesha}
obtains a power saving for the corresponding smoothly weighted sum.
He uses the finite type hypothesis to choose the step of an arithmetic
progression \cite[Lemma~2.1 and (3.4)--(3.6)]{Yesha} and then applies
a higher derivative test. Here we only need
\(S_N(\e(\ell N\Phi))\to0\). We prove this for every irrational
$\alpha$ by Weyl--van der Corput differencing, first along \(P\)
and then along \(Q\). Write
\(\Delta_V g(y)=g(y+V)-g(y)\). For a fixed positive integer \(H\), averaging the shifts \(iP\) for
\(1\le i\le H\) and applying Cauchy--Schwarz (the van der Corput
inequality) yields 
\[
 |S_N(\e(\ell N\Phi))|^2\le S_N(1)\,
 S_N\!\left(\left|\frac1H\sum_{i=1}^H \e\Big(\ell N\Phi(\,\cdot+iP)\Big)\right|^2\right)
 +o(1).
\]
On expanding the square, the diagonal contributes \(S_N(1)^2/H\).
For \(i>i'\) the product is
\[
 \e\Big(\ell N\Phi(y+iP)\Big)\overline{\e\Big(\ell N\Phi(y+i'P)\Big)}
 =\e\bigl(\ell N\Delta_{(i-i')P}\Phi(y+i'P)\bigr).
\]
Removing the shift \(i'P\) in the sum costs \(o(1)\). Thus all off-diagonal terms will tend to zero provided that, for each
fixed positive integer \(r\),
\begin{equation}\label{convergence}
S_N\bigl(\e(\ell N\Delta_{rP}\Phi)\bigr)\to 0.   \end{equation}
 
To prove \eqref{convergence}, we take a positive integer $M$, average the shifts $tQ$ for
$1\le t\le M$, and factor out $\e(\ell N\Delta_{rP}\Phi(y))$ at
each $y$. This gives
\begin{equation}\label{differencetwice}
  \left|S_N\bigl(\e(\ell N\Delta_{rP}\Phi)\bigr)\right|
 \le S_N\left(\left|\frac1M\sum_{t=1}^M
       \e(\ell N\Delta_{tQ}\Delta_{rP}\Phi)\right|\right)+o(1).   
\end{equation}

By \eqref{eq:basis-lengths}, from any subsequence  of \(N\)'s  we can extract a further subsequence  along which
\[
 q_{j+1}P\to  A=(A_1,A_2)^{\mathsf T},\qquad
 \frac{N}{q_{j+1}}Q\to  B=(B_1,B_2)^{\mathsf T}.
\]
Since $N|\det(P,Q)|=1$, we have $|\det(A,B)|=1$. Along this
subsequence, for fixed $r,t$ and uniformly in $y\in R$,
\begin{equation}\label{eq:bulk-mixed}
 N\Delta_{tQ}\Delta_{rP}\Phi(y)\to  rtG(y),
 \qquad G(y)=A^{\mathsf T} \nabla^2 \Phi(y)B .
\end{equation}
Indeed, applying the fundamental theorem of calculus twice gives
\[
 N\Delta_{tQ}\Delta_{rP}\Phi(y)
 =\int_0^r\!\int_0^t
 (q_{j+1}P)^{\mathsf T}\nabla^2\Phi(y+zP+wQ)
 \left(\frac N{q_{j+1}}Q\right)\dd w\dd z .
\]
The integrand converges uniformly to $G(y)$ since $P,Q\to0$ and the Hessian matrix
$\nabla^2\Phi$ is continuous on a compact neighborhood of $R$.

By \eqref{differencetwice}, \eqref{eq:bulk-mixed} and \eqref{eq:bulk-riemann},  we have that, along this
subsequence,
\[
 \limsup_{N\to\infty}
 \left|S_N\bigl(\e(\ell N\Delta_{rP}\Phi)\bigr)\right|
 \le \int_R\left|\frac1M\sum_{t=1}^M\e(\ell rtG(y))\right|\dd y .
\]
Since $\Phi(u,v)=uF(v)$, we obtain
\[
 G(u,v)=(A_1B_2+A_2B_1)F'(v)+A_2B_2\,uF''(v).
\]
The identity $\theta F'=-F(1+F)$ gives $F'<0$ and $F''>0$.
If $A_2B_2\ne0$, then $G$ is strictly monotone in $u$ for fixed
$v$. Otherwise $|A_1B_2+A_2B_1|=|\det(A,B)|=1$, so $G=\pm F'$
is strictly monotone in $v$. In either case we see that $\ell rG(u,v)\in\Z$ only
on a set of area zero. Elsewhere the average of the geometric
progression tends to zero as $M\to\infty$. Its modulus is at most
one, so the integral tends to zero by dominated convergence.
We thus show that \(\left|S_N\bigl(\e(\ell N\Delta_{rP}\Phi)\bigr)\right|\)
tends to zero along a further subsequence of every subsequence, and hence
along the full sequence, proving \eqref{convergence}.

Returning to the expansion of the square, we obtain
\[
 \limsup_{N\to\infty}|S_N(\e(\ell N\Phi))|^2\le |R|^2/H .
\]
Letting $H\to\infty$ proves the lemma.
\end{proof}

Yesha proved the following asymptotic formula for non-Liouville
irrational $\alpha$, with $(\eta_1,\eta_2)=(\delta,\eta)$ in his notation.
We deduce it for every irrational $\alpha$ from Lemma~\ref{lem:roots}
by counting integer points in the intervals given by \eqref{eq:root-window}.

\begin{proposition}[{cf.~\cite[Lemma~4.3]{Yesha}}]\label{prop:bulk}
Let $s>0$ and let $\delta,\eta>0$ satisfy $\delta+\eta<1$. Then
\begin{equation}\label{eq:bulk}
 \lim_{N\to\infty}\frac1N
 \sharp\left\{(n,h)\in\N^2:
 \begin{array}{c}
 n\ge\delta N,\ h\ge\eta N,\ n+h\le N,\\
 \norm{x_{n+h}-x_n}\le s/N
 \end{array}\right\}
 =s(1-\delta-\eta)^2 .
\end{equation}
\end{proposition}

\begin{proof}
For every pair \((n,h)\) counted in \eqref{eq:bulk},
\(\eta\le u=h/N\le1-\delta\) and \(\eta\le h/n\le1/\delta\).
By \eqref{eq:nearest}, \(v=k-\alpha h\) is at distance at most \(s/N\)
from \(\theta\log(1+h/n)\). Fix a compact interval
\(I\subset(0,\infty)\) containing
\([\theta\log(1+\eta),\theta\log(1+1/\delta)]\) in its interior. For
large \(N\) it suffices to restrict the count to
\((u,v)\in R:=[\eta,1-\delta]\times I\).

For each such lattice point $(u,v)$, write $z=\{hF(v)\}$ and $i=n-\lfloor hF(v)\rfloor$. 
Then
\[
 n-hF(v)=i-z,\qquad \frac nN=uF(v)+\frac{i-z}{N}.
\]
By \eqref{eq:root-window}, only a bounded range of $i$ need be
considered. For each $i$ the limiting inequalities are
\begin{equation}\label{region}
 \delta\le uF(v)\le1-u,\qquad |i-z|\le su|F'(v)|.    
\end{equation}
Indeed, the exact constraints on $n/N$ are $\delta\le n/N\le1-u$,
and the two endpoints for $n-hF(v)$ differ from
$\pm su|F'(v)|$ by $O(N^{-1})$ uniformly on $R$.

We claim that, for each \(i\), the count divided by \(N\) tends to the
volume of the set of \((u,v,z)\in R\times[0,1)\) defined by the
inequalities \eqref{region}. Indeed, in the
closed box $R\times[0,1]$, each of the equalities $uF(v)=\delta$
and $uF(v)=1-u$ determines at most one $u$ for fixed $v$. The equality
$|i-z|=su|F'(v)|$ determines at most two values of $z$ for fixed
$(u,v)$. Thus these surfaces  have volume zero. By compactness,
outside any fixed open neighborhood of them the exact and limiting
conditions agree for large $N$. By Lemma~\ref{lem:roots}, the
normalized count on each box in $R\times[0,1)$ tends to its volume.
Approximating the region by finite unions of boxes and covering the surfaces by finitely many boxes of arbitrarily small total volume proves the claim.

We now follow the proof of \cite[Lemma~4.1]{Yesha}, using
indicator functions in place of smooth weights. For fixed $u,v$,
summing over $i$ and integrating over $z$ gives
\[
 \sum_{i\in\Z}\int_0^1\mathbf1_{\{|i-z|\le su|F'(v)|\}}\dd z
 =2su|F'(v)|,
\]
since $i-z$ ranges over $(i-1,i]$ as $z$ ranges over $[0,1)$.
For fixed $u\in[\eta,1-\delta]$, put $x=uF(v)$. Whenever
$\delta\le x\le1-u$, we have $v=\theta\log(1+u/x)\in I$.
Since $|\dd x|=u|F'(v)|\dd v$, the limit in \eqref{eq:bulk} is
\[
 2s\int_\eta^{1-\delta}\int_\delta^{1-u}\dd x\dd u
 =s(1-\delta-\eta)^2. \qedhere
\]
\end{proof}

\section{Proof of the pair correlation criterion}\label{sec:ppc}

By Section~\ref{sec:prelim}, we may assume that $\alpha$ is irrational
and $\theta>0$. For any $s>0$, symmetry gives
\[
 \frac{NR_N(s)}2
 =\sharp\{(n,h)\in\N^2:n+h\le N,\ \norm{x_{n+h}-x_n}\le s/N\}.
\]
Proposition~\ref{prop:bulk} gives the asymptotic count for
\(n\ge\delta N\) and \(h\ge\eta N\). It remains to determine when the
remaining pairs contribute negligibly as \(\delta,\eta\to0\). By
Proposition~\ref{prop:bulk}, this negligibility is equivalent to PPC.

\subsection{Sufficiency}
Fix $s>0$ and take $N>2s$
so that $k$ in \eqref{eq:nearest} is unique.

Following Yesha \cite[\S5]{Yesha}, we estimate the contributions
of small $h$ and small $n$ separately.

\medskip
\noindent\emph{\underline{Pairs with $n\ge\delta N$ and $h\le H$.}}\quad 
Fix $0<\delta<1$. For $1\le H\le N$, put
\[
 B_N(H)=\sharp\left\{(n,h)\in\N^2:
 \begin{array}{c}
 n\ge\delta N,\ h\le H,\ n+h\le N,\\
 \norm{x_{n+h}-x_n}\le s/N
 \end{array}\right\}.
\]
For non-Liouville irrational $\alpha$, Yesha
\cite[Lemma~5.1, (5.1)]{Yesha} obtains a bound $O(H+N^{1-\sigma})$
for some $\sigma>0$, even without the restriction $n+h\le N$
when $\delta N\le n\le N$. This suffices for both applications below.
Taking $H=\eta N$ gives $O(\eta N)+o(N)$, and taking $H=N$ gives
the $O(N)$ bound needed on each dyadic block.

We need a version of this estimate that also applies to the Liouville
numbers satisfying \eqref{eq:criterion}. The discrepancy estimate
\cite[Lemma~2.2]{Yesha} used in Yesha's proof requires $\alpha$ to be
of finite Diophantine type. We first derive a bound in terms of a
single denominator $q$ that holds for every irrational $\alpha$.

For each fixed $h\ge1$, \eqref{eq:nearest} and $n\ge\delta N$ give,
as in \cite[(5.2)]{Yesha},
\[
 0<\norm{h\alpha}
 \le \theta\log(1+h/n)+s/N
 \le \frac{\theta h/\delta+s}{N}.
\]
This is impossible for large $N$. In particular, we may exclude
all $h\le 2s/\theta$ once $N$ is sufficiently large. For the
remaining $h$, \eqref{eq:location} and $n+h\le N$ give
\[
 \frac{\theta}{2}<\theta-\frac{s}{h}
 \le N(k/h-\alpha)\le\frac{\theta}{\delta}+s.
\]
Thus every $k/h$ lies in
\[
 I=\left[\alpha+\frac{\theta}{2N},\,
          \alpha+\frac{\theta/\delta+s}{N}\right].
\]
In particular, only approximations from above to \(\alpha\)  enter this estimate.

Choose a reduced fraction $p/q$ of least positive denominator in $I$.
Since $|I|\ll_{\theta,s,\delta}1/N$, \eqref{eq:others} bounds the
number of pairs with $k/h\ne p/q$ by $O_{\theta,s,\delta}(H)$.
The slope $p/q$ contributes nothing if $q>H$. If $q\le H$,
\eqref{eq:single} bounds its contribution by
$O_{s,\theta}((N/q)\log(2H/q))$. Since $2H/q\le(1+H/q)^2$,
we obtain, uniformly for $1\le H\le N$,
\[
 B_N(H)\ll_{\theta,s,\delta} H+\frac Nq\log\!\left(1+\frac Hq\right).
\]

For comparison, if $\alpha$ is of type $\tau\ge2$ in the sense of
\cite[(2.1)]{Yesha}, then $q^{-\tau}\ll_{\alpha,\tau} p/q-\alpha\ll_{\theta,s,\delta}1/N$,
so $q\gg N^{1/\tau}$. Thus
\[
 B_N(H)\ll H+N^{1-1/\tau}\log(2N).
\]
This improves the second term $N^{1-1/(\tau(\tau-1))+\varepsilon}$
in \cite[Lemma~5.1]{Yesha}. For $\tau=2$ we even have $B_N(H)\ll H$,
since $(N/q)\log(1+H/q)\le NH/q^2$. These bounds also hold in
Yesha's range $\eta_1N\le n\le cN$, $h\le H\le N$ with $0<\eta_1\le c$. Indeed, take
an integer $D>c+1$ and apply the bounds with $N,\delta,s$ replaced
by $DN,\eta_1/D,Ds$, respectively.

Now assume \eqref{eq:criterion}. This is the only point in the proof
of sufficiency where we use it directly. Since $p/q$ approaches
$\alpha$ from above and
\[
 \log\frac1{p/q-\alpha}=\log N+O_{\theta,s,\delta}(1),
\]
the equivalent condition \eqref{eq:rational} gives $\log N=o(q)$.
The choice of $q$ is independent of $H$, so
\[
 \frac Nq\log\!\left(1+\frac Hq\right)\le\frac{N\log(2N)}q=o(N).
\]
Thus, as $N\to\infty$ with $\delta$ fixed, uniformly for $1\le H\le N$,
\begin{equation}\label{eq:smallh}
 B_N(H)\le C_{\theta,s,\delta}H+o(N).
\end{equation}

\medskip
\noindent\emph{\underline{Pairs with $n\le\delta N$ and arbitrary $m>n$.}}\quad
For non-Liouville irrational $\alpha$, \eqref{eq:smalln} below
follows from Yesha \cite[Lemma~5.2]{Yesha} with
$H=\lfloor\delta N\rfloor$. His dyadic Cauchy--Schwarz argument
applies under \eqref{eq:criterion} once we use \eqref{eq:smallh}
in place of his Lemma~5.1. We present it using sums of indicators of
arcs in place of vectors of interval counts.

Apply \eqref{eq:smallh} with $N=H=M$, $\delta=1/2$ and $2s$ in
place of $s$. The bound includes every pair $M/2<n<m\le M$ at distance at most
  $2s/M$. Including both orders and the diagonal, we deduce that
\[
 \sharp\{(n,m): M/2<n,m\le M, \ \norm{x_m-x_n}\le 2s/M\}
 \ll_{\alpha,\theta,s}M
\]
for all positive integers $M$, after increasing the implied constant for
the finitely many small $M$.

Now fix $N>4s$. For each integer $1\le M\le N$ put
\[
 g_M(y)=\sum_{M/2<n\le M}\mathbf1_{B(x_n,s/N)}(y),\qquad y\in\T.
\]
The radius is $s/N$ for every $M$. Two balls can intersect only if
their centres are at distance at most $2s/N\le2s/M$, and each
intersection has measure at most $2s/N$. This gives the analogue
of \cite[(5.4)]{Yesha},
\[
 \int_{\T}g_M^2\dd \lambda
 =\sum_{M/2<n,m\le M}
   \lambda\bigl(B(x_n,s/N)\cap B(x_m,s/N)\bigr)
 \ll_{\alpha,\theta,s}\frac MN .
\]
If the centres are at distance at most $s/N$, the intersection has
measure at least $s/N$. Thus, for $1\le M,L\le N$,
\[
\begin{aligned}
 &\sharp\{M/2<n\le M,\ L/2<m\le L:\ \norm{x_m-x_n}\le s/N\} \\
 \le&~\frac Ns\int_{\T}g_M g_L\dd \lambda
 \le\frac Ns
  \left(\int_{\T}g_M^2\dd \lambda\int_{\T}g_L^2\dd \lambda\right)^{1/2}
 \ll_{\alpha,\theta,s}\sqrt{ML}.
\end{aligned}
\]

For $n$ take the intervals $(M/2,M]$ with $M=\lfloor 2^{-j}\delta N\rfloor$,
$j\ge0$, omitting $M=0$. Since the next upper endpoint is
$\lfloor M/2\rfloor$, each integer $1\le n\le\delta N$ occurs
exactly once. Likewise, take $L=\lfloor 2^{-i}N\rfloor>0$, $i\ge0$,
for $1\le m\le N$. Summing the bound for two intervals gives
\begin{align}
 &{}\,\quad\sharp\{1\le n<m\le N:\ n\le\delta N,\ \norm{x_m-x_n}\le s/N\}
 \notag\\
 &\ll_{\alpha,\theta,s} 
 N\sqrt\delta\sum_{i,j\ge0}2^{-(i+j)/2}
 \ll_{\alpha,\theta,s}N\sqrt\delta .\label{eq:smalln}
\end{align}

\medskip
\noindent\emph{\underline{Combining the counts.}}\quad
As in Yesha's proof of Theorem~1.1 in \cite[\S6]{Yesha}, fix
$\delta,\eta>0$ with $\delta+\eta<1$ and split the pairs into
the three disjoint ranges
\[
 \begin{array}{lll}
(1)& n\ge\delta N, & h\ge\eta N;\\[1pt]
(2)& n\ge\delta N, & h<\eta N;\\[1pt]
(3)& n<\delta N, & 1\le h\le N-n.
 \end{array}
\]
Apply \eqref{eq:bulk} for the first, \eqref{eq:smallh} with
$H=\eta N$ for the second and \eqref{eq:smalln} for the third.
Dividing by $N$ and taking lower and upper limits yields
\[
 \begin{aligned}
 s(1-\delta-\eta)^2
 &\le \liminf_{N\to\infty}\frac{R_N(s)}2
 \le \limsup_{N\to\infty}\frac{R_N(s)}2 \\
 &\le s(1-\delta-\eta)^2
       +C_{\theta,s,\delta}\eta+C_{\alpha,\theta,s}\sqrt\delta .
 \end{aligned}
\]
Since the coefficient of $\eta$ may depend on $\delta$, we first
let $\eta\to0$ with $\delta$ fixed, then let $\delta\to0$.
This proves $R_N(s)\to2s$ for every $s>0$; the sufficiency is
therefore established.

\subsection{Necessity}
Suppose \eqref{eq:criterion} fails. We rule out PPC by constructing, along a subsequence of \(N\), sufficiently
many pairs at distance at most \(1/N\) with \(h=o(N)\).

For a convergent $p/q>\alpha$, let
\[
 T=\frac{\theta}{p/q-\alpha}.
\]
Thus the derivative of $\alpha x+\theta\log x$ at $x=T$ is
$\alpha+\theta/T=p/q$. For $p/q=p_j/q_j$, \eqref{eq:cf} gives
$\log T=\log q_{j+1}+\log q_j+O_\theta(1)$. Since
\eqref{eq:criterion} fails, we can take a subsequence of convergents
from above along which $T\to\infty$ and $\log T\ge cq$ for some
fixed $c>0$.

If $q\mid h$, then $hp/q$ is an integer. To bound the distance
of $x_{n+h}-x_n$ from zero modulo one, we use the identity
\[
 h\alpha+\theta\log(1+h/n)-\frac{hp}{q}
 =\theta\int_n^{n+h}\left(\frac1t-\frac1T\right)\,{\rm d}t .
\]
For $n\ge T$, the absolute value of the right-hand side is at most
\begin{equation}\label{estimate:integral}
 \frac{\theta h(n-T)}{T^2}+\frac{\theta h^2}{T^2},
\end{equation}
since $0\le 1/T-1/t\le (n+h-T)/T^2$ on $[n,n+h]$.

Set $N=\lfloor2T\rfloor$. To make both terms in \eqref{estimate:integral} at most $1/(4T)$, we
take positive multiples $h$ of $q$ with $h\le T^{1/3}$ and
integers $n$ with
\[
 T\le n\le T+\frac{T}{4\theta h}.
\]
The first term is then at most $1/(4T)$ and the second is at most
$\theta T^{-4/3}=o(1/T)$. Thus for large $T$,
$\norm{x_{n+h}-x_n}\le 1/(2T)\le 1/N$. Also
\[
 n+h\le T+\frac{T}{4\theta q}+T^{1/3}=T+o(T)\le N
\]
since $q\to\infty$.

For each such $h$ the interval for $n$ has length
$T/(4\theta h)\ge T^{2/3}/(4\theta)$, so it contains
$\gg_\theta T/h$ integers. Distinct choices of $n,h$ give distinct
pairs $(n,n+h)$. Since $q\le c^{-1}\log T$,
\[
 \log(T^{1/3}/q)=\tfrac13\log T-\log q
 =\bigl(\tfrac13+o(1)\bigr)\log T .
\]
Consequently,
\[
 \sum_{\substack{1\le h\le T^{1/3}\\q\mid h}}\frac Th
 =\frac Tq\sum_{1\le t\le T^{1/3}/q}\frac1t
 \gg \frac{T\log T}{q}\gg_c N .
\]
We have obtained at least $bN$ pairs for some $b=b(\theta,c)>0$.

Fix $\delta,\eta>0$ with $\delta+\eta<1$. Since $T^{1/3}=o(N)$,
all the constructed pairs have $h<\eta N$ for large $T$.
They are therefore disjoint from the pairs in \eqref{eq:bulk}.
Proposition~\ref{prop:bulk} holds for every irrational $\alpha$,
so its limit with $s=1$ holds along the same subsequence
$N=\lfloor2T\rfloor$. Adding the two counts gives
\[
 \limsup_{N\to\infty}\frac{R_N(1)}2
 \ge (1-\delta-\eta)^2+b,
\]
where $b$ is independent of $\delta$ and $\eta$. Letting
both $\delta$ and $\eta$ tend to zero gives
\[
 \limsup_{N\to\infty}R_N(1)\ge 2+2b>2.
\]
This rules out PPC and completes the proof of Theorem~\ref{thm:ppc}.

\section{The Borel--Cantelli property}

In this section, following  Boshernitzan and  Chaika \cite{BC}, we establish some
criteria for Borel--Cantelli sequences, and thereby prove
Theorem~\ref{thm:bc}.

\begin{lemma}[a covering criterion] Let  $(z_n)$ be a sequence in $\T$. For $D>0$ and $M\in\mathbb{N}$, write
\[
 U_M(D)=\bigcup_{n\le M}B(z_n,D/M),\qquad U_M=U_M(1).
\]
Suppose   there exist $c_0>0$ and $p\ge1$ such that, for every finite union of intervals $J\subset\T$,
\begin{equation}\label{eq:bc-local-cover}
 \liminf_{M\to\infty}\lambda(J\cap U_M)\ge c_0\lambda(J)^p.
\end{equation}
Then $(z_n)$ is a Borel--Cantelli sequence.    
\end{lemma}
 

\begin{proof}
Fix a nonincreasing sequence of positive radii $(r_n)$ with
$r_n\to0$ and $\sum_n r_n=\infty$. Set $S=\limsup_n B(z_n,r_n)$.
We first establish the following strengthening of
\cite[Corollary~6]{BC}.
For every measurable set $J\subset\T$ and every fixed $D>0$,
\begin{equation}\label{SvsU}
\lambda(J\cap S)\ge\liminf_{M\to\infty}\lambda(J\cap U_M(D)).  
\end{equation}

Fix $L$ with $r_L<1/2$ and set $E_L=\bigcup_{n\ge L}B(z_n,r_n)$.
For $M\ge L$, let $K_M$ be the number of connected components of
$E_L$ that meet $\{z_L,\ldots,z_M\}$. For $L\le n\le M$, the ball
$B(z_n,D/M)$ lies in the $D/M$-neighborhood of the component
containing $z_n$; each such neighborhood increases the measure by at most \(2D/M\). 
Counting the first $L-1$ balls separately, we obtain
\begin{equation}\label{coveringbound}
 \lambda(J\cap U_M(D))
 \le \lambda(J\cap E_L)+\frac{2D}{M}(L-1+K_M).   
\end{equation}

We claim that $\liminf_{M\to\infty}K_M/M=0$. Otherwise, for some
positive integer $q$, we have $K_{qj}\ge j$ for all large $j$.
Order the components of $E_L$ by the first index $n\ge L$ for which
$z_n$ lies in the component. Since $K_{qj}\ge j$, the $j$th
component $C_j$ contains some $z_n$ with $L\le n\le qj$.
The ball $B(z_n,r_n)$ is connected and contained in $E_L$, so it
lies entirely in $C_j$. By monotonicity,
\[
 \lambda(C_j)\ge 2r_n\ge 2r_{qj}.
\]
The components are disjoint, so summing over all large $j$ gives
$\sum_j r_{qj}<\infty$, a contradiction to   $\sum_n r_n=\infty$. 

For this fixed $L$, the error term in the covering bound \eqref{coveringbound} thus tends
to zero along a subsequence. Hence
\[
 \liminf_{M\to\infty}\lambda(J\cap U_M(D))\le\lambda(J\cap E_L).
\]
Since $E_L\downarrow S$ as $L\to\infty$, continuity from above
proves \eqref{SvsU}.

Taking $D=1$ and using \eqref{eq:bc-local-cover}, we obtain
$\lambda(J\cap S)\ge c_0\lambda(J)^p$ for every finite union of
intervals $J$. By regularity of Lebesgue measure, choose finite
unions of intervals $J_i$ with $\lambda(J_i\mathbin{\triangle}S^c)\to0$.
Then $\lambda(J_i)\to\lambda(S^c)$ and
\[
 c_0\lambda(J_i)^p\le\lambda(J_i\cap S)
 \le\lambda(J_i\mathbin{\triangle}S^c)\to0.
\]
Thus $\lambda(S^c)=0$.
\end{proof}

\begin{lemma}[A close-pair criterion]\label{lem:bc-pairs}
Let $(z_n)$ be a sequence in $\T$. Write \(I_N=\{N+1,N+2,\ldots,2N\}\).
Suppose that for each interval $J\subset\T$,
\[
 \frac1N\sharp\{n\in I_N:z_n\in J\}\to \lambda(J).
\]
 If, for some fixed $s\ge1$,
\[
 \sharp\{(m,n)\in I_N\times I_N:m\not=n,\ \norm{z_n-z_m}<s/N\}=O(N),
\]
then $(z_n)$ is a Borel--Cantelli sequence.
\end{lemma}

\begin{proof}
Let $\rho_N=\sum_{n\in I_N}\mathbf 1_{B(z_n,1/(4N))}$.
Two such balls of radius \(1/(4N)\) can meet only when their centres are at distance less than
$1/(2N)$, and their intersection has measure at most $1/(2N)$.
Expanding the square and using the close-pair bound gives
$\int_{\T}\rho_N^2\dd \lambda=O(1)$.

For each finite union of intervals $J$, uniform distribution over $I_N$ yields
\begin{equation}\label{eq:bc-block-mass}
 \int_J\rho_N\dd \lambda=\tfrac12\lambda(J)+o_J(1).
\end{equation}
Indeed, the integral differs from
$(2N)^{-1}\sharp\{n\in I_N:z_n\in J\}$ only through centres $z_n$ within
$1/(4N)$ of $\partial J$. Their number is $o_J(N)$, as one sees by
first counting in a fixed \(\epsilon\)-neighborhood of $\partial J$ and then letting
\(\epsilon\) tend to zero.

For each sufficiently large $M$ choose a power of two $N$ with
$2N\le M<4N$. Then $\{\rho_N>0\}\subset U_M$. By the Cauchy--Schwarz inequality we obtain
\[
 \lambda(J\cap U_M)\ge
 \frac{\bigl(\int_J\rho_N\dd \lambda\bigr)^2}
      {\int_{\T}\rho_N^2\dd \lambda}.
\]
Thus \eqref{eq:bc-local-cover} holds with $p=2$; the Borel--Cantelli
property follows.
\end{proof}

\begin{proposition}[A second-difference criterion]\label{prop:bc-diff} Let $(a_n)$ be  a real sequence, and set $\Delta^2a_n=a_{n+2}-2a_{n+1}+a_n$.
Suppose that for some $0<c\le C$,  $\sigma\in\{-1,1\}$, and for all sufficiently large $n$,
\begin{equation}\label{eq:bc-curvature}
 c n^{-2}\le \sigma\Delta^2a_n\le C n^{-2}.
\end{equation}
Then $(t a_n\bmod 1)$ is a Borel--Cantelli sequence for every real $t\ne0$.
\end{proposition}

\begin{proof}
Since multiplication by \(t\ne0\) preserves \eqref{eq:bc-curvature} after
adjusting \(c,C\) and \(\sigma\), we may assume without loss of
generality that \(t=1\). Put \(d_n=a_{n+1}-a_n\).
Since $\sum_n|d_{n+1}-d_n|<\infty$, the limit $\ell=\lim_n d_n$ exists.
The differences $d_{n+1}-d_n$ eventually have constant sign, so
\[
 |d_n-\ell|=\sum_{j=n}^{\infty}|d_{j+1}-d_j|\asymp n^{-1}.
\]
In particular, for $b_n=a_n-\ell n$ the increments $b_{n+1}-b_n$ eventually
have constant sign.

Suppose first that $\ell=p_0/q_0$ is rational, with $q_0\ge1$. On the
subsequence $n=q_0k$ we have $a_{q_0k}\equiv b_{q_0k}\pmod 1$. The increments
$b_{q_0(k+1)}-b_{q_0k}$ have constant sign for large $k$ and absolute
value comparable to $1/k$, by summing $d_j-\ell$ over $q_0$ terms.
Choose a fixed $\eta>0$ sufficiently small. For $\eta M\le q_0k\le M$, the total variation of $b_{q_0k}$ exceeds one
for all large $M$, by comparison with $\sum_{\eta M/q_0\le k<M/q_0}1/k$.
Each step has length $O_{q_0,\eta}(1/M)$.
Thus, for $z_n=a_n\bmod 1$ and some fixed $D>0$, we have
$U_M(D)=\T$ for all sufficiently large $M$. For any admissible
sequence of radii $(r_n)$, the estimate \eqref{SvsU} with $J=\T$ gives
\[
 \lambda\Bigl(\limsup_n B(z_n,r_n)\Bigr)
 \ge \liminf_{M\to\infty}\lambda(U_M(D))=1.
\]
This also covers $\ell=0$.

We turn to the case where \(\ell\) is irrational and handle it following
the framework of Lemma~\ref{lem:bc-pairs}. We begin with the assertion
that the points \(a_n\bmod 1\) with \(n\in I_N\) are uniformly
distributed as \(N\to\infty\). This is a variant of
\cite[Theorem~3.3]{KN}; a short proof is given below. For each fixed \(j\in\mathbb{Z}\setminus\{0\}\), the partial
sums of \(\e(j\ell n)\) are bounded, and
\[
\sum_{n\in I_N}|\e(jb_{n+1})-\e(jb_n)|
\ll_j \sum_{n\in I_N}|d_n-\ell|\ll_j 1.
\]
Partial summation gives \(\sum_{n\in I_N}\e(ja_n)=O_{j,\ell}(1)\). Dividing by \(N\) and applying Weyl's criterion
yields the assertion.

 Now we carry out the counting by classifying the pairs according to the
reduced fraction \(k/h\), then delete the indices responsible for the
exceptional fraction of small denominator, and   establish the
covering estimate after deletion.

\smallskip\noindent\emph{\underline{Counting by reduced fractions.}}\quad
Consider $n,n+h\in I_N$ with $h\ge1$ and $\norm{a_{n+h}-a_n}<1/N$.
For $N>2$ there is a unique integer $k$ with $|a_{n+h}-a_n-k|<1/N$.
Since $a_{n+h}-a_n=h\ell+O(h/N)$, all the fractions $k/h$ lie in
$[\ell-A/N,\ell+A/N]$ for a fixed $A>0$. For a fixed $h$, the increment of
$a_{n+h}-a_n$ as $n$ increases by one is
\(
 d_{n+h}-d_n=\sum_{i=n}^{n+h-1}\Delta^2a_i
\); by \eqref{eq:bc-curvature} this increment has constant sign and absolute value
comparable to $h/N^2$. Hence, for fixed \(h,k\), there are at most \(O(1+N/h)=O(N/h)\) values
of \(n\) satisfying \(|a_{n+h}-a_n-k|<1/N\). This is the discrete
analogue of the derivative estimate in the proof of
Lemma~\ref{lem:slopes} (see \cite[proof of Lemma~5.1, following (5.3)]{Yesha}).
If $k/h=p/q$ in lowest terms, then $(h,k)=(lq,lp)$. Summing over
$l$, we obtain an upper bound
\[
\ll\sum_{l\le N/q} \frac N{lq} \ll \frac Nq\log\frac{2N}{q}
\]
for the number of pairs \((n,n+h)\) giving this fraction \(p/q\).

The distance between distinct reduced fractions $p/q$ and $p'/q'$ is at
least $1/(qq')$. Thus the interval $[\ell-A/N,\ell+A/N]$ contains at most
one fraction with $q<\kappa\sqrt N$ if $\kappa>0$ is sufficiently small.
For the other fractions, group the denominators in dyadic ranges
\(Q\le q<2Q\) with \(\kappa\sqrt N\le Q\le N\). The spacing is at least
\(1/(4Q^2)\), so each group contains \(O(1+Q^2/N)=O(Q^2/N)\)
fractions, and each such fraction contributes
\(\ll(N/Q)\log(2N/Q)\) pairs \((n,n+h)\). Therefore, summing over \(Q\), we find that, apart from the fraction with
\(q<\kappa\sqrt N\), the other fractions contribute in total
\[
\ll \sum_{Q}\frac{Q^2}{N}\cdot\frac{N}{Q}\log\frac{2N}{Q}
\ll \sum_Q Q\log\frac{2N}{Q}\ll N .
\]
where the last bound follows from $\sum_{j\ge0}(j+1)2^{-j}<\infty$.

\smallskip\noindent\emph{\underline{Deleting indices for the exceptional fraction.}}\quad
Fix $0<\varepsilon<1$. If a fraction $p/q$ with $q<\kappa\sqrt N$ occurs,
put $y_n=a_n-np/q$ and $v_n=y_{n+1}-y_n=d_n-p/q$.
Delete from $I_N$ all indices $n$ with $|v_n|<\varepsilon/N$.
The sequence $v_n$ is monotone on $I_N$ and each step has absolute
value $\gg N^{-2}$. The deleted indices therefore form an interval
containing at most $O(\varepsilon N+1)$ integers. If there is no such
fraction, we keep all indices.

Let \(E\) be the set of retained indices. If \(p/q\) occurs, then the
indices with \(v_n\le-\varepsilon/N\) and those with \(v_n\ge
\varepsilon/N\) form at most two intervals, denoted \(I_-\) and \(I_+\). On each interval $y_n$ is monotone. In a fixed residue
class modulo $q$ its consecutive values of 
\(y_n\) are separated on the real line
by at least $q\varepsilon/N$. Also throughout $I_N$, \(|d_n-\ell|\asymp  1/N\), and thus   $|v_n|\ll1/N$, 
so the range of $y_n$ on the whole block \(I_N\)
has bounded length.
Fix $n\in E$. For a pair  \((n,m)\) giving the fraction $p/q$, we have  $m\equiv n\pmod q$ and $\norm{y_m-y_n}<1/N$.
Only $O(1)$ integer translates of $(y_n-1/N,y_n+1/N)$ meet the range
of $y_m$. On each of the two intervals \(I_-\) and \(I_+\),
the spacing bound gives
$O(1+1/(q\varepsilon))$ choices for $m$ in these translates, including
choices on the opposite side of the deleted indices. Summing over $n$
and adding the contribution of the other fractions gives
\begin{equation}\label{eq:bc-deletion}
 \begin{aligned}
 \sharp(I_N\setminus E)&\ll\varepsilon N+1,\\
 \sharp\{(m,n)\in E\times E:m\not=n,\ \norm{a_n-a_m}<1/N\}&\ll N/\varepsilon .
 \end{aligned}
\end{equation}
The implied constants are independent of $N$ and $\varepsilon$.

\smallskip\noindent\emph{\underline{Covering after deletion.}}\quad
For $z_n=a_n\bmod1$, put
\[
 f_{N,\varepsilon}=\sum_{n\in E}\mathbf 1_{B(z_n,1/(4N))}.
\]
Expanding the square as in Lemma~\ref{lem:bc-pairs} and using
\eqref{eq:bc-deletion} yields $\int_{\T} f_{N,\varepsilon}^2\dd \lambda
\ll 1/\varepsilon$. By uniform distribution, the whole block satisfies the integral estimate
\eqref{eq:bc-block-mass} before deletion, and each deleted index removes
at most \(1/(2N)\) from the integral.
Hence,   for each finite union of intervals $J$,
\[
 \liminf_{N\to\infty}\int_J f_{N,\varepsilon}\dd \lambda
 \ge \tfrac12\lambda(J)-O(\varepsilon).
\]
For $\lambda(J)>0$, take $\varepsilon=c_1\lambda(J)$ with $c_1>0$
sufficiently small that the right hand side is at least $\lambda(J)/4$.
For each large $M$ choose a power of two $N$ with $2N\le M<4N$. Then
$\{f_{N,\varepsilon}>0\}\subset U_M$, and Cauchy--Schwarz gives
\[
 \liminf_{M\to\infty}\lambda(J\cap U_M)
 \gg \varepsilon\lambda(J)^2=c_1\lambda(J)^3 .
\]
This proves \eqref{eq:bc-local-cover} with $p=3$ and completes the proof.
\end{proof}

\begin{proof}[Proof of Theorem~\ref{thm:bc}]
For $x_n=n\alpha+\theta\log n$ we have
\[
 \Delta^2x_n
 =\theta\log\frac{n(n+2)}{(n+1)^2}
 =\theta\log\!\left(1-\frac1{(n+1)^2}\right)
 \sim-\frac{\theta}{n^2}.
\]
For every $\theta\ne0$ this satisfies \eqref{eq:bc-curvature}.
Proposition~\ref{prop:bc-diff} with $t=1$ now proves the theorem for every $\alpha\in\R$.
\end{proof}

\appendix
\section{The two signs and the cohomological equation}
\label{app:co}

In this appendix, we present a direct proof of the equivalence of
conditions \textup{(II)} and \textup{(III)} from Remark~\ref{re}, as
promised.

Fix an irrational \(\alpha\) and \(\theta>0\), and write
\(x_n^\pm=n\alpha\pm\theta\log n\). For the rotation by \(\alpha\)
on \(\T\), consider the cohomological equation
\begin{equation}\label{eq:cohomological}
 u(x+\alpha)-u(x)=f(x),\qquad x\in\T.
\end{equation}
Integrating over \(\T\) shows that \(f\) must have mean zero.

\begin{theorem}
The following conditions   are equivalent.
\begin{enumerate}
\item[\textup{(II)}] Both \((x_n^+)\) and \((x_n^-)\) have PPC.
\item[\textup{(III)}] For every real-analytic \(f:\T\to\R\) with
 \(\int_\T f\dd\lambda=0\), the equation~\eqref{eq:cohomological}
 admits a real-analytic solution \(u:\T\to\R\).
\end{enumerate}
\end{theorem}

\begin{proof}
Taking Fourier coefficients in \eqref{eq:cohomological} gives
\begin{equation}\label{eq:cohomological-fourier}
 \bigl(\e(k\alpha)-1\bigr)\widehat u(k)=\widehat f(k),
 \qquad k\in\Z.
\end{equation}
Here \(|\e(k\alpha)-1|=2|\sin(\pi k\alpha)|\asymp\norm{k\alpha}>0\)
for \(k\ne0\). For \(\beta=\alpha\) or \(-\alpha\), put
\(y_n=n\beta+\theta\log n\). Then \(y_n=x_n^+\) or \(-x_n^-\),
respectively. Since reflection preserves distances, \textup{(II)}
is equivalent to PPC for \((y_n)\) for both choices of \(\beta\).

Let \(P_N(s)\) count the \emph{close pairs} \((n,h)\in\N^2\) satisfying
\(n+h\le N\) and \mbox{\(\norm{y_{n+h}-y_n}\le s/N\)}.
Then \(R_N(s)=2P_N(s)/N\) for \((y_n)\). By
Proposition~\ref{prop:bulk}, which extends Yesha's
Lemma~4.3 \cite{Yesha} to every irrational $\beta$, we have
\begin{equation}\label{eq:app-bulk}
 \frac1N\sharp\{(n,h)\text{ close}:n\ge\delta N,\ h\ge\eta N\}
 \longrightarrow s(1-\delta-\eta)^2
\end{equation}
for fixed \(s,\delta,\eta>0\) with \(\delta+\eta<1\).

\medskip
\noindent\underline{\(\textup{(II)} \Longrightarrow  \textup{(III)}\)}.\quad
For \(f\) as in \textup{(III)}, analyticity gives
\(|\widehat f(k)|\ll_f\exp(-2a|k|)\) for some \(a>0\).
We claim that \(\norm{k\alpha}\ge\exp(-ak)\) for all large \(k\in\N\).

Otherwise, along a subsequence the nearest integer to \(k\alpha\)
lies on the same side of \(k\alpha\). Choosing \(\beta=\pm\alpha\)
accordingly gives \(0<p-k\beta=\norm{k\alpha}<\exp(-ak)\) with \(p\in\Z\).
Put
\[
 T=\frac{\theta}{p/k-\beta}=\frac{\theta k}{\norm{k\alpha}},
 \qquad N=\lfloor2T\rfloor .
\]
Then \(T>\theta k\exp(ak)\), so \(k\ll_a\log T\).
Take \(k\mid h\), \(1\le h\le T^{1/3}\) and \(T\le n\le T+T/(4\theta h)\).
For large \(k\), \(n+h\le T+T/(4\theta k)+T^{1/3}\le N\).
Since \(\beta+\theta/T=p/k\) and \(hp/k\in\Z\),
\[
 \norm{y_{n+h}-y_n}
 \le\theta\int_n^{n+h}\left(\frac1T-\frac1t\right)\dd t
 \le\frac{\theta h(n-T+h)}{T^2}
 \le\frac1{4T}+\theta T^{-4/3}\le\frac1N .
\]
Each \(h\) gives \(\gg_\theta T/h\) choices of \(n\). Since \(k\ll_a\log T\),
\[
 \sharp\{\text{such pairs}\}\gg_\theta
 \frac Tk\sum_{t\le T^{1/3}/k}\frac1t
 \gg_\theta\frac{T\log T}{k}\gg_{\theta,a}N .
\]
Since \(h=o(N)\), these pairs are disjoint from those in
\eqref{eq:app-bulk} at \(s=1\) for large \(N\). Hence
\(\limsup_{N\to\infty}P_N(1)/N\ge(1-\delta-\eta)^2+c\)
with \(c>0\) independent of \(\delta,\eta\). Letting
\(\delta,\eta\downarrow0\) contradicts \textup{(II)}.

Set \(\widehat u(0)=0\) and \(\widehat u(k)=\widehat f(k)/(\e(k\alpha)-1)\)
for \(k\ne0\). By the claim and \eqref{eq:cohomological-fourier},
\(|\widehat u(k)|\ll_{\alpha,f}\exp(-a|k|)\). Thus \(\sum_k\widehat u(k)\e(kz)\)
converges locally uniformly for \(\lvert\operatorname{Im}z\rvert<a/(2\pi)\).
It is real on \(\R\) by conjugate symmetry and solves
\eqref{eq:cohomological} term by term since \(\widehat f(0)=0\).

\medskip
\noindent\underline{\(\textup{(III)} \Longrightarrow  \textup{(II)}\)}.\quad
Fix \(\beta=\pm\alpha\) and \(s>0\).
For \(a>0\), take
\[
 f_a(x)=2\sum_{k\ge1}\exp(-ak)\sin(2\pi kx).
\]
This function has mean zero and is analytic for
\(\lvert\operatorname{Im}z\rvert<a/(2\pi)\). For a solution \(u_a\)
given by \textup{(III)}, \eqref{eq:cohomological-fourier} and
\(\norm{q\alpha}=\norm{q\beta}\) yield that, for all \(q\ge1\) and \(p\in\Z\),
\begin{equation}\label{eq:app-test}
 \exp(-aq)=|\widehat f_a(q)|
 \le 2\pi\norm{u_a}_\infty\norm{q\alpha}
 \le 2\pi\norm{u_a}_\infty|q\beta-p|.
\end{equation}

\smallskip
\noindent\emph{Small shifts.}\quad
We derive the analogue of Yesha's estimate
\cite[Lemma~5.1, (5.1)]{Yesha} directly from \eqref{eq:app-test}.
For a close pair with \(n\ge\delta N\) and \(h\le H\le N\), choose
\(k\in\Z\) with \(|h\beta+\theta\log(1+h/n)-k|\le s/N\). Then
\[
 \left|\frac kh-\beta\right|
 \le\frac{\theta}{n}+\frac{s}{Nh}\le\frac DN,\qquad D=\theta/\delta+s .
\]
As in the proof of Lemma~\ref{lem:slopes}, for fixed \(h,k\)
the derivative of \(\theta\log(1+h/x)\) has modulus
at least \(\theta h/N^2\) on \([1,N-h]\). Thus there are at most
\(1+2sN/(\theta h)\ll_{s,\theta}N/h\) choices of \(n\).

Choose a reduced fraction \(p/q\) of least denominator in
\([\beta-D/N,\beta+D/N]\). Then \(q\to\infty\) by irrationality.
The slope \(k/h=p/q\) requires \(h=tq\), so it contributes nothing
if \(q>H\). Otherwise
\[
 \sharp\{\text{pairs of slope }p/q\}
 \ll_{s,\theta}\frac Nq\sum_{t\le H/q}\frac1t
 \ll_{s,\theta}\frac Nq\log\frac{2H}{q}.
\]
Since \(|q\beta-p|\le Dq/N\), \eqref{eq:app-test} gives
\(\exp(-aq)\le C_a q/N\) with \(C_a=2\pi D\norm{u_a}_\infty\). Hence
\[
 0\le\frac1q\log\frac{2H}{q}
 \le\frac1q\log\frac{2N}{q}\le a+\frac{\log(2C_a)}q .
\]
Since \(q\to\infty\) independently of \(H\) and \(C_a\) is fixed for
each \(a>0\), letting \(N\to\infty\) and then \(a\downarrow0\)
gives \(o(N)\) pairs uniformly in \(H\).

For \(k/h\ne p/q\), group the shifts into \(L/2<h\le L\),
where \(L=2^{-j}H\), \(j\ge0\). By minimality of \(q\), we have \(q\le h\), and
\[
 0<|qk-ph|\le q|k-h\beta|+h|q\beta-p|\le 2DqL/N .
\]
Each of the \(O_D(qL/N)\) possible integers \(qk-ph\) fixes \(h\bmod q\)
since \((p,q)=1\). This leaves \(O(L/q)\) choices of \(h\), each
determining \(k\). Hence
\[
 \sharp\{\text{pairs in this group}\}
 \ll_{s,\theta,\delta}\frac{qL}{N}\cdot\frac Lq\cdot\frac NL=L .
\]
Summing over \(j\) and adding the contribution of \(p/q\) yields,
for fixed \(0<\delta<1\) and uniformly in \(1\le H\le N\),
\begin{equation}\label{eq:app-smallh}
 \sharp\{(n,h)\text{ close}:n\ge\delta N,\ h\le H\}
 \le C_{s,\theta,\delta}H+o(N).
\end{equation}

\smallskip
\noindent\emph{Small initial indices.}\quad
We again use the argument of Yesha \cite[Lemma~5.2, in particular (5.4)]{Yesha}.
By \eqref{eq:app-smallh} with \(N=H=M\), \(\delta=1/2\) and
\(2s\) in place of \(s\), there are \(O_{\alpha,\theta,s}(M)\) pairs
\(M/2<n,m\le M\) at distance \(\le2s/M\), counting both orders and the diagonal.

Fix \(N>4s\). Put \(F_0=0\) and \(F_M=\sum_{n=1}^M\mathbf1_{B(y_n,s/N)}\)
for \(1\le M\le N\). Intersecting arcs have centres at distance
\(\le2s/N\le2s/M\) and overlap in length at most \(2s/N\).
Expanding the square and then applying the triangle inequality over
successive halvings of \(M\) gives
\[
 \|F_M-F_{\lfloor M/2\rfloor}\|_2^2\ll M/N,\qquad
 \|F_M\|_2\ll\sum_{j\ge0}\sqrt{2^{-j}M/N}\ll\sqrt{M/N}.
\]
Close pairs give overlap at least \(s/N\), so by Cauchy--Schwarz
\[
 \sharp\{\text{close pairs with }n<\delta N\}
 \le\frac Ns\int_\T F_{\lfloor\delta N\rfloor}F_N\dd\lambda
 \ll_{\alpha,\theta,s}N\sqrt\delta .
\]
Together with \eqref{eq:app-bulk} and \eqref{eq:app-smallh} at \(H=\eta N\),
this yields
\[
 \limsup_{N\to\infty}\left|\frac{P_N(s)}N-s(1-\delta-\eta)^2\right|
 \le C_{s,\theta,\delta}\eta+C_{\alpha,\theta,s}\sqrt\delta .
\]
We first let \(\eta\downarrow0\) and then \(\delta\downarrow0\), as in \cite[\S6]{Yesha}.
This gives \(P_N(s)/N\to s\) for both signs.
\end{proof}

\bigskip

\noindent{\bf AI Declaration.}
In the course of this work, OpenAI's ChatGPT was consulted for assistance
with parts of the proof of Theorem~\ref{thm:ppc}. The authors wrote the
manuscript and independently verified all its contents; the model was
subsequently used for proofreading and review of the manuscript. The
authors bear full responsibility for the paper.

\medskip

\noindent{\bf{Acknowledgements.} } This work is supported by National Key R$\&$D Program of China (No. 2024YFA1013700) and NSFC (Nos. 12671113 and 12331005), and the Fundamental Research Funds for the Central Universities.

\bigskip

\noindent School of Mathematics and Statistics, Huazhong University of Science and Technology, Wuhan 430074, China.

\noindent\textit{Email address:} \texttt{tanbo@hust.edu.cn}

\bigskip

\noindent School of Mathematics and Statistics, Huazhong University of Science and Technology, Wuhan 430074, China.

\noindent\textit{Email address:} \texttt{zhangzhen\_@hust.edu.cn}
\bigskip

\noindent School of Mathematics and Statistics, Wuhan University of Technology, Wuhan 430070, China.

\noindent\textit{Email address:} \texttt{zhouql@whut.edu.cn}

\end{document}